\documentclass[11pt,reqno,oneside]{amsart}
\usepackage[T1]{fontenc}
\usepackage{lmodern}
\usepackage{amssymb,mathtools,booktabs}
\usepackage[letterpaper,textwidth=6.15in,textheight=8.95in,headheight=14pt]{geometry}
\usepackage[expansion=false]{microtype}
\usepackage[hidelinks,bookmarksnumbered]{hyperref}

\newtheorem{mainthm}{Theorem}

\newtheorem{theorem}{Theorem}[section]
\newtheorem{proposition}[theorem]{Proposition}
\newtheorem{lemma}[theorem]{Lemma}
\newtheorem{corollary}[theorem]{Corollary}
\numberwithin{equation}{section}

\newcommand{\R}{\mathbb R}
\newcommand{\Z}{\mathbb Z}
\newcommand{\M}{\mathcal M}
\newcommand{\G}{\mathcal G}
\newcommand{\fa}{\mathfrak a}
\newcommand{\Cplus}{\mathfrak a^{+}}
\newcommand{\princ}{\varrho}
\newcommand{\op}{\iota}
\newcommand{\dual}[1]{[#1]_{\vee}}
\newcommand{\xx}{\mathbf x}
\newcommand{\ip}[2]{\langle #1,#2\rangle}
\newcommand{\norm}[1]{\lVert #1\rVert}
\newcommand{\trans}{\mathsf T}
\newcommand{\dd}{\mathrm d}
\newcommand{\Rexp}{\mathbb R_{\exp}}
\DeclareMathOperator{\SL}{SL}
\DeclareMathOperator{\PSL}{PSL}
\DeclareMathOperator{\PGL}{PGL}
\DeclareMathOperator{\SO}{SO}
\DeclareMathOperator{\Hit}{Hit}
\DeclareMathOperator{\Mod}{Mod}
\DeclareMathOperator{\Sym}{Sym}
\DeclareMathOperator{\tr}{tr}
\DeclareMathOperator{\diag}{diag}
\DeclareMathOperator{\Diag}{Diag}
\DeclareMathOperator{\Span}{span}
\DeclareMathOperator{\pr}{pr}
\newcommand{\doi}[1]{\mbox{\href{https://doi.org/#1}{\textup{doi:\,#1}}}}
\newcommand{\arxiv}[1]{\href{https://arxiv.org/abs/#1}{arXiv:#1}}
\title[Finite spectral rigidity for Hitchin representations along Dehn-twist orbits]
  {Finite spectral rigidity for Hitchin representations along Dehn-twist orbits}
\author{Haolong Wang}
\address{School of Mathematical Sciences, Soochow University,
  1 Shizi Street, Suzhou 215006, China}
\email{20254007002@stu.suda.edu.cn}
\date{}
\subjclass[2020]{Primary 57K20, Secondary 22E40, 20F65, 03C64}
\keywords{Hitchin representations, marked length spectrum rigidity, Dehn twists,
  nonseparating simple closed curves, o-minimality, duality}
\hypersetup{pdftitle={Finite spectral rigidity for Hitchin representations along Dehn-twist orbits},
  pdfauthor={Haolong Wang},
  pdfsubject={Marked spectral rigidity on the Hitchin component},
  pdfkeywords={Hitchin representations, marked length spectrum rigidity,
    Dehn twists, nonseparating simple closed curves, o-minimality, duality},
  pdflang={en}}

\begin{document}

\begin{abstract}
Let \(S\) be a closed oriented surface of genus \(g\ge3\),
\(n\ge3\), and \(d=(2g-2)(n^2-1)\).
Given any essential simple closed curve \(c\) and any finite family
of real analytic logarithmic spectral functions definable in the
real exponential field and nonconstant on the principal Fuchsian ray,
there is an oriented nonseparating simple closed curve whose
\(2d+1\) consecutive Dehn-twist iterates about \(c\) determine
\(\PSL_n(\R)\)-Hitchin characters for each function, with fibers
exactly duality classes for opposition-invariant functions and
singletons otherwise. Constancy on the principal Fuchsian ray
precludes rigidity up to duality even on all nontrivial closed curves.
\end{abstract}
\maketitle

\section{Introduction}
\subsection{The marked data}

Finite marked length data determine a hyperbolic metric on a closed
surface. For Hitchin representations, a closed curve carries several
natural spectral measurements. We study finite rigidity when the
testing curves must lie in a consecutive segment of the orbit of
one prescribed Dehn twist.

Let \(S\) be a closed, connected, oriented surface of genus \(g\ge3\),
fix \(n\ge3\), and write \(\Gamma=\pi_1(S)\).
A Hitchin representation is a homomorphism
\(\rho:\Gamma\to\PSL_n(\R)\) deformable to the composition of
a Fuchsian representation with the principal embedding
\(\PSL_2(\R)\to\PSL_n(\R)\) induced by
\(\Sym^{n-1}(\R^2)\) \cite{Hitchin}.
Write \(\M=\Hit_n(S)\) for the space of Hitchin representations
modulo \(\PGL_n(\R)\)-conjugacy. Its points will be called
\emph{characters}. The marking is fixed throughout.
By Hitchin's theorem, the dimension is
\[
 d=\dim\M=(2g-2)(n^2-1).
\]

Oriented closed curves are considered up to free homotopy, hence
as conjugacy classes in \(\Gamma\). For essential simple curves
we also use their isotopy classes. Write \(i(c,\delta)\) for
geometric intersection number, \(\Mod(S)\) for the
orientation-preserving mapping class group, and \(T_c\) for the
positive Dehn twist about an essential simple closed curve \(c\)
\cite[Chapter~3]{FM}. We allow \(c\) to be separating.

For \(X\in\M\) represented by \(\rho\), let \(\tau X\) be its
contragredient class, represented by
\(\gamma\mapsto\rho(\gamma)^{-\trans}\), where \(\trans\) denotes
transpose. Write \(\dual{X}=\{X,\tau X\}\) for its duality class;
\(X\) is self-dual if \(\tau X=X\).
For a nontrivial oriented closed curve \(\gamma\), let
\(\mu_1>\cdots>\mu_n>0\) be the eigenvalue moduli of a
determinant-one lift of \(\rho(\gamma)\). Labourie's theorem
\cite{Labourie} gives real eigenvalues of distinct moduli
(see \cite[Theorem~2.2]{BCL}); these moduli are independent
of the lift. Put
\[
 \fa=\{x\in\R^n:\textstyle\sum_j x_j=0\},\qquad
 \Cplus=\{x\in\fa:x_1>\cdots>x_n\}.
\]
In the diagonal Cartan space \(\fa\) and its open positive Weyl
chamber \(\Cplus\), the \emph{logarithmic spectrum} is
\[
 x_\gamma(X)=(\log\mu_1,\ldots,\log\mu_n)\in\Cplus.
\]
Unless otherwise indicated, the inner product and norm on \(\fa\)
are Euclidean. The simple roots and fundamental weights are
\[
 \alpha_i(x)=x_i-x_{i+1},\qquad
 \omega_i(x)=x_1+\cdots+x_i\qquad(1\le i<n).
\]
For a function \(F\) on \(\Cplus\), an essential simple closed
curve \(c\) and an oriented nonseparating simple closed curve \(\delta\),
set
\begin{equation}\label{eq:data}
 \Phi_{F,c,\delta}(X)=\bigl(F(x_{T_c^j\delta}(X))\bigr)_{j=0}^{k-1},
 \qquad k=2d+1 .
\end{equation}
The index \(j\) and the orientation transported from \(\delta\)
are part of the marked data. Rigidity up to duality means that
equal data for \(X,Y\) imply \(Y\in\dual{X}\).

\subsection{Main results}
\begin{mainthm}[Basic spectral measurements]\label{thm:examples}
For every essential simple closed curve \(c\), separating or
nonseparating, there is an oriented nonseparating simple closed curve
\(\delta\) with the following properties.
\begin{enumerate}
\item[\textup{(i)}] The map \(\Phi_{F,c,\delta}\) is injective for each
of the functions
\[
 e^{x_1},\qquad \sum_{j=1}^n e^{x_j},\qquad
 \alpha_i,\ \omega_i\quad (2i\ne n).
\]
\item[\textup{(ii)}] The fiber of \(\Phi_{F,c,\delta}\) through \(X\)
is \(\dual{X}\) for each of the functions
\[
 x_1-x_n,\qquad \norm{x}_2,\qquad
 \alpha_{n/2},\ \omega_{n/2}\quad\textup{(the last two for even \(n\))}.
\]
\end{enumerate}
\end{mainthm}

The first two functions in \textup{(i)} give the spectral radius
\(\mu_1\) and the absolute trace \(\lvert\tr\widetilde\rho(\gamma)\rvert\)
of a determinant-one lift \(\widetilde\rho(\gamma)\). The first two
in \textup{(ii)} give the Hilbert length, with the normalization
\[
 h_X(\gamma)=\log(\mu_1/\mu_n)=x_1-x_n,
\]
and, up to a choice of metric scale, the translation length on
the Riemannian symmetric space \(\SL_n(\R)/\SO(n)\) (see
Lemma~\ref{lem:metric}). The same \(k\) curves work for all of these measurements.

Inversion and duality act by opposition,
\begin{equation}\label{eq:op}
 x_{\gamma^{-1}}(X)=x_\gamma(\tau X)=\op x_\gamma(X),
 \qquad \op x=(-x_n,\ldots,-x_1).
\end{equation}
For a marked hyperbolic metric \(J\), let \(X_J\) be the associated
principal character and \(\ell_J(\gamma)\) the hyperbolic length of
\(\gamma\). The principal locus is identified with Teichm\"uller
space. The weights of \(\Sym^{n-1}\) give
\begin{equation}\label{eq:principal}
 x_\gamma(X_J)=\ell_J(\gamma)\princ,\qquad
 \princ_j=\tfrac12(n+1-2j),\qquad \op\princ=\princ.
\end{equation}
We refer to \(\{t\princ:t>0\}\) as the principal Fuchsian ray.
The determinant pairing gives an \(\SL_2(\R)\)-equivariant
isomorphism \(\R^2\simeq(\R^2)^*\). Taking symmetric powers yields
\(\tau X_J=X_J\), so duality preserves the component \(\M\).

Definability is understood throughout with real parameters in
the real exponential field \(\Rexp=(\R,+,\cdot,<,\exp)\), which is
o-minimal by Wilkie's theorem \cite{Wilkie}. Analyticity on the
chamber is real analyticity in the hyperplane \(\fa\).
We recall the relevant dimension theory in
Section~\ref{sec:parameters}.

\begin{mainthm}[Definable analytic measurements]\label{thm:main}
Let \(\mathcal F\) be a finite family of definable real analytic functions
\(F:\Cplus\to\R\) such that \(t\mapsto F(t\princ)\) is nonconstant on
\((0,\infty)\) for every \(F\in\mathcal F\). For every essential simple
closed curve \(c\), there is an oriented nonseparating simple closed
curve \(\delta\) such that for all \(F\in\mathcal F\) and all \(X\in\M\),
\[
 \Phi_{F,c,\delta}^{-1}\bigl(\Phi_{F,c,\delta}(X)\bigr)=
 \begin{cases}
   \{X\} & \text{if } F\circ\op\not\equiv F,\\
   \dual{X} & \text{if } F\circ\op\equiv F .
 \end{cases}
\]
Conversely, for any function \(F\) constant on the principal ray,
even its values on all nontrivial closed curves fail to determine
a character up to duality.
\end{mainthm}

The converse follows from \eqref{eq:principal} since the principal
locus is a copy of Teichm\"uller space consisting of self-dual
characters. For instance, when \(g=n=3\), the theorem gives a common segment
of \(k=2\cdot32+1=65\) marked curves.

\subsection{Relation to earlier work}

\paragraph{The number and topology of the tests.}
On the principal locus, spectral radius rigidity reduces by
\eqref{eq:principal} to hyperbolic length rigidity.
Schmutz \cite{Schmutz} embedded closed-surface Teichm\"uller space
by \(6g-5\) length functions; see also Hamenst\"adt
\cite[Section~4]{Ham}. Pereira \cite{Pereira} studies quantitative
length coordinates on the thick part of moduli space, with at most
\(12g-12\) closed geodesics and logarithmic length bounds in the
genus. Our topological constraint is that successive marked curves
differ by the same prescribed Dehn twist.

\paragraph{Spectra on the whole group.}
Hitchin \cite{Hitchin} constructed the components containing the
principal representations, and Labourie \cite{Labourie} developed
their flag-curve description. Dreyer \cite{Dreyer} extended
logarithmic eigenvalue functions to H\"older geodesic currents.
The simple root flows of Bridgeman, Canary, Labourie and Sambarino
\cite{Roots} have periods given by adjacent logarithmic gaps.
Their spectral rigidity theorem \cite[Theorem~1.2]{Pressure}
uses the signed dominant eigenvalue on the whole group and gives
conjugacy for irreducible projective Anosov representations into
special linear groups. Dal'Bo and Kim \cite{DK} studied marked
translation length rigidity for Zariski-dense representations
into semisimple groups.

For closed strictly convex real projective structures, Cooper and
Delp \cite{CD} identified projective duality as the ambiguity in
the marked Hilbert length spectrum. In arbitrary Hitchin rank,
the independence theorem of Dai and Martone \cite[Lemma~6.12]{DM}
implies full marked Hilbert length rigidity up to duality:
since \(x_1-x_n=\sum_{i=1}^{n-1}\alpha_i(x)\), equality for two
characters in distinct duality classes would give a relation with
coefficients \(1,-1\) in their independence criterion.
Gupta \cite{Gupta} studies domination of length functions by
comparison with characters in the symplectic or split orthogonal
locus.

\paragraph{Simple curves and finite sets.}
Bridgeman, Canary and Labourie \cite[Theorems~1.1 and~1.2]{BCL}
proved spectral radius rigidity on oriented nonseparating simple
curves in genus at least three, and obtained a finite determining
family for absolute traces. Their Theorem~9.1 gives simple Hilbert
length rigidity up to duality in dimension three. Ghosh
\cite[Theorem~0.1.2 in the preprint]{Ghosh} proved finite rigidity
up to a target automorphism by comparing Jordan projections on
a bounded word ball.

The author's earlier work \cite{Wang} establishes simple Hilbert
length rigidity up to duality using matched twists and rational
relations among logarithmic spectra. It also proves finite
determination of Hilbert length equalities on arbitrary curve
families and finite rigidity within Schottky orbits. Here we
obtain a uniform bound on the number of consecutive tests under
an arbitrary prescribed Dehn twist, for general definable
analytic spectral measurements.

\paragraph{Deformations and independence.}
Goldman \cite{GoldmanFlows} relates holonomy functions to flows
obtained by cutting and regluing along curves. Long \cite{Long}
computes derivatives of lengths along twist-bulge deformations,
Zhang \cite{Zhang} develops higher-rank Fenchel--Nielsen coordinates,
and Sun, Wienhard and Zhang \cite{SWZ} construct generalized
twist and eruption flows and global coordinates.
The use of transverse eigenbases and spectral projections in
simple length rigidity goes back to \cite[Sections~3--5]{BCL}.
We use synchronized twist words to vary several characters at once
and to recover a common change of marking at integral times.

\subsection{Proof strategy}
Section~\ref{sec:twists} constructs real twist flows whose integral
times realize changes of marking. The spectral expansion in
Section~\ref{sec:expansion} leads to a direct-sum description of
the span of simultaneous spectra in Section~\ref{sec:span}.
Section~\ref{sec:velocities} realizes this span by derivatives of
conjugated twist flows. In Section~\ref{sec:parameters}, a fixed
word gives a spectral submersion away from a parameter set of
codimension at least \(k\). Section~\ref{sec:collision} uses a
forest of spectral coincidences to obtain \(k\) independent
dimension constraints. Since \(k>2d\), the resulting exceptional
parameter set has positive codimension even after allowing the
pair of characters to vary. An integer point outside it gives
the desired curve. Section~\ref{sec:applications} applies the
criterion to concrete spectral measurements.

\section{Hitchin characters and real twists}\label{sec:twists}

\subsection{Holonomy and transverse bases}
We use the projective quotient throughout. In matrix coordinates,
\(\PGL_n(\R)=\mathrm{GL}_n(\R)/\R^\times\), and
\(\PSL_n(\R)\) is the quotient of \(\SL_n(\R)\) by its center.
The based loops in the surface-group presentation below provide
matrix coordinates, while their oriented free homotopy classes
provide the spectral measurements.

By Hitchin's theorem \cite{Hitchin} in the formulation of
\cite[Theorem~2.1]{BCL}, \(\M\) is a connected real analytic
manifold diffeomorphic to \(\R^d\). Every nontrivial holonomy has a
unique lift to \(\SL_n(\R)\) whose eigenvalues are all positive
\cite[Section~2.4]{BCL}; we refer to it as the positive lift.
We choose lifts element by element and interpret products
projectively, without assuming these choices form a homomorphism.
An eigenbasis of a positive lift is always ordered by decreasing
eigenvalue unless stated otherwise.

Fix the standard surface-group presentation, with based oriented
simple loops \(a,b\) meeting once on the first handle:
\[
 \Gamma=\left\langle a,b,a_2,b_2,\ldots,a_g,b_g\ \middle|\
 [a,b]\prod_{\nu=2}^g[a_\nu,b_\nu]=1\right\rangle,\qquad
 [a,b]=aba^{-1}b^{-1}.
\]
We use the same notation for these loops and their associated
free homotopy classes in spectral expressions. Write \(A,B\)
for their positive lifts. For a matrix \(B\) and index sets \(I,J\),
\(B_{I,J}\) denotes the submatrix with rows in \(I\) and columns
in \(J\), each in increasing order.

\begin{lemma}\label{lem:minors}
In an eigenbasis of \(A\), every square minor of \(B\) is nonzero,
and conversely with \(A,B\) exchanged. The projective centralizer
of the pair is trivial.
\end{lemma}
\begin{proof}
Equip \(S\) with an auxiliary hyperbolic metric. Let \(L\) be
the axis of the deck transformation \(a\) in its universal cover,
that is, the geodesic joining its two fixed points at infinity. Its stabilizer is cyclic, so the intersection
pairing of \(a,b\) excludes \(bL=L\). An embedded collar of the
simple geodesic separates \(L\) and \(bL\) by a positive distance.
Thus \(a,bab^{-1}\) have disjoint axes with distinct endpoints.
For an eigenbasis \((v_i)\) of \(A\), the vectors \(Bv_j\)
form an eigenbasis for the holonomy of \(bab^{-1}\). The
transverse bases theorem \cite[Corollary~4.1]{BCL} says that
the appropriate selections of vectors from these two bases are
linearly independent. In the chosen basis it gives
\[
 0\ne\det\big((v_i)_{i\notin I},(Bv_j)_{j\in J}\big)
      =\pm\det B_{I,J}\qquad (|I|=|J|).
\]
The argument is symmetric. A projective centralizer preserves the
positive lifts, hence is represented by a diagonal matrix satisfying
\((d_i-d_j)B_{ij}=0\) for all \(i,j\). Thus all \(d_i\) coincide.
\end{proof}

\subsection{Normalized matrix coordinates}
For a matrix \(A\) with simple positive eigenvalues \(\lambda_j\) put
\begin{equation}\label{eq:projector}
 \Pi_j(A)=\prod_{h\ne j}\frac{A-\lambda_h I}{\lambda_j-\lambda_h},
 \quad \log A=\sum_j(\log\lambda_j)\Pi_j(A),
 \quad A^t=\sum_j e^{t\log\lambda_j}\Pi_j(A).
\end{equation}

The eigenvalues are analytic by the implicit function theorem.
Nonzero columns of the \(\Pi_j(A)\) give local analytic choices of eigenvectors.
Write \(\Diag\) for diagonal matrix formation and \(\diag\) for
diagonal extraction. In the ordered eigenbasis of \(A\), conjugate
the tuple by \(\Diag(1,B_{12},\ldots,B_{1n})\). Here conjugation by \(D\) means \(M\mapsto DMD^{-1}\)
on every matrix of the tuple. The normalization \(N\) so obtained has
\[
 A=\Diag(\lambda_1,\ldots,\lambda_n),\qquad B_{1j}=1\quad(2\le j\le n).
\]
Lemma~\ref{lem:minors} makes \(N\) analytic even on nearby tuples
before imposing the surface relation. The only remaining changes of
basis are scalar, so \(N\) is constant on conjugacy classes.

\begin{proposition}\label{prop:model}
The normalized tuples form a semialgebraic real analytic model of
\(\M\) of dimension \(d\).
\end{proposition}
\begin{proof}
The local analytic change of basis and its inverse identify the
representation space near a Hitchin tuple with the product of the
normalization slice (the tuples satisfying the displayed conditions)
and a neighborhood in \(\PGL_n(\R)\). Indeed the slice is
transverse to conjugation. At a normalized tuple the variation by
\(I+tH\) gives
\[
 \begin{aligned}
 (HA-AH)_{ij}&=(\lambda_j-\lambda_i)H_{ij} &&(i\ne j),\\
 (HB-BH)_{1j}&=H_{11}-H_{jj} &&(j>1,\ H\text{ diagonal}).
 \end{aligned}
\]
These variations account for all \(n^2-1\) normalization equations.
The analytic quotient structure at irreducible representations
\cite{Goldman,Hitchin} therefore gives the asserted manifold and dimension.

On determinant-one tuples impose the normalization, the surface relation
modulo the center,
simple positive spectra on all generators and the nonvanishing
minors of \(B\). These are semialgebraic conditions. Every tuple
is irreducible since an \(A\)-invariant subspace is a coordinate
subspace and \(B\) has no zero entries. The component containing a
normalized principal tuple is path connected and semialgebraic
\cite[Theorem~3.9]{Coste}. Its paths project to Hitchin characters.
Conversely \(N(\M)\) is connected and lies in this set, hence equals
that component.
\end{proof}

\subsection{Twist flows}
The mapping class group \(\Mod(S)\) acts on characters by
inverse precomposition: for a representative of \(f\) acting
on \(\Gamma\), the new representation is \(\rho\circ f^{-1}\).
The choice of representative automorphism does not affect the
conjugacy class. Thus
\begin{equation}\label{eq:action}
 x_\gamma(fX)=x_{f^{-1}\gamma}(X),\qquad f\tau=\tau f .
\end{equation}
Fixed changes of marking and duality are analytic and semialgebraic
in normalized coordinates, by evaluation of matrix words, selection
of positive lifts and normalization.

Keeping all other generators fixed, define the following real
twist flows (with normalization to be applied afterwards):
\begin{equation}\label{eq:flows}
 P_t(A,B)=(A,BA^t),\qquad Q_t(A,B)=(AB^t,B).
\end{equation}
More generally,
\[
 DA=AD\ \Longrightarrow\ [A,BD]=[A,B],\qquad
 EB=BE\ \Longrightarrow\ [AE,B]=[A,B].
\]
A positive diagonal multiplier of determinant one in the relevant
eigenbasis is joined to the identity by its real powers. Thus the
deformed tuple stays in the Hitchin component and the varying lifts
remain positive. By \eqref{eq:projector} both flows are analytic
and definable in \(\Rexp\), with inverses at time \(-t\). They commute with
\(\tau\) since \((A^t)^{-\trans}=(A^{-\trans})^t\).
Conjugation equivariance permits normalization at the end of a word.

On the first handle a twist supported in a parallel annulus inserts
the core on the returning branch of the crossing loop. Thus
\(b\mapsto ba\) and \(a\mapsto ab\) realize the two twists up to
sign. By the change of coordinates principle and the Dehn--Lickorish
theorem \cite[Sections~1.3, 3.1 and Theorem~4.1]{FM}, finitely many
twists about nonseparating curves generate \(\Mod(S)\), which acts
transitively on oriented nonseparating simple closed curves.
Choose flows \(D_1^t,\ldots,D_q^t\) including \(P_t,Q_t\) and
conjugates by changes of marking realizing these generators at
time \(\pm1\). Put
\[
 \G=\langle D_\nu^t:1\le\nu\le q,\ t\in\R\rangle,\qquad
 \langle D_\nu^1:1\le\nu\le q\rangle=\operatorname{im}
  \big(\Mod(S)\to\operatorname{Diff}(\M)\big).
\]
We use \emph{word} to mean a finite composition of these flows,
read from right to left. Each occurrence of a flow in a word has its
own time parameter. At integer times such a word acts by a mapping
class; at general real times it is an analytic diffeomorphism of
\(\M\), not necessarily induced by a homeomorphism of \(S\).
The notation \(\operatorname{Diff}(\M)\) denotes the group of
diffeomorphisms of \(\M\).

\begin{lemma}\label{lem:free}
Let \(T=T_c\) for any essential simple closed curve \(c\).
Then \(\dual{T^hX}\ne\dual{X}\) for \(X\in\M\) and \(h\in\Z\setminus\{0\}\).
\end{lemma}

\begin{proof}
Since \(T\) commutes with \(\tau\), a return to \(\dual{X}\) would
give \(T^{2h}X=X\). Suppose \(T^m X=X\) for some \(m\ne0\), and let a
projective matrix implement the corresponding change of marking.

If \(c\) is nonseparating, use \(a=c\). The twist fixes the generators
of a second handle, so Lemma~\ref{lem:minors} makes the conjugating
matrix trivial. The substitution \(B\mapsto BA^{\pm m}\) would force
\(A^m\) to be projectively trivial, contradicting the distinct
eigenvalue moduli. If \(c\) separates, base the loops on one side.
The twist fixes that side and conjugates the other side by
\(c^{\pm m}\), as seen by following a base arc across the annulus.
Both sides have positive genus. A handle on the first side again
forces the conjugating matrix to be trivial. A handle on the second
side then forces the holonomy of \(c^m\) to be projectively trivial,
which is equally impossible.
\end{proof}

\section{An expansion for the logarithmic spectrum}\label{sec:expansion}

At integer times \(P_m\) in \eqref{eq:flows} replaces \(B\) by \(BA^m\). Different adjacent
eigenvalue ratios of \(A^m\) can decay at equal or commensurable
rates. To separate the linear terms before restricting to these
rates, we allow all diagonal entries of the multiplier to vary
subject to determinant one.

\subsection{The characteristic polynomial}

Work in an ordered eigenbasis of \(A\). For \(s\in\fa\) put
\[
 C_s=B\Diag(e^{s_1},\ldots,e^{s_n}),\qquad
 z_j=e^{s_{j+1}-s_j},\qquad r_j=e_j-e_{j+1}\quad(1\le j<n).
\]
Here \(e_i\) are the standard coordinate vectors. By
Section~\ref{sec:twists}, \(C_s\) has positive simple spectrum.
Denote the vector of its ordered logarithmic eigenvalues by \(y(s,B)\).
Although individual \(s_i\) need not approach finite limits, the
ratios \(z_j\) tend to zero when all the consecutive differences
\(s_j-s_{j+1}\) tend to positive infinity. We need an expansion in
all the \(z_j\) simultaneously. For the
dominant eigenvalue along a ray, compare \cite[Lemma~5.1]{BCL}.

For an index set \(K\) let \(\Delta_K=\det B_{K,K}\) (a principal
minor). Write
\(I_j=\{1,\ldots,j\}\), \(\Delta_j=\Delta_{I_j}\), \(\Delta_0=1\)
and \(I'_j=I_{j-1}\cup\{j+1\}\) for \(j<n\).

\begin{lemma}\label{lem:exp}
For \(z_j>0\) sufficiently small one has
\begin{equation}\label{eq:exp}
 y(s,B)=s+f(z,B),\qquad
 f(z,B)=f(0,B)+\sum_{j=1}^{n-1}c_j z_j r_j+O(\norm{z}^2),
\end{equation}
where \(f\) is analytic near \((0,B)\), allowing \(B\) to vary in
the full matrix space, and
\begin{equation}\label{eq:cross}
 c_j=\frac{\det B_{I_j,I'_j}\det B_{I'_j,I_j}}{\Delta_j^2}\ne0.
\end{equation}
\end{lemma}

\begin{proof}
Put \(t_i=e^{s_i}\), \(t_K=\prod_{i\in K}t_i\), and similarly
for \(u_K\). Seeking eigenvalues \(t_i u_i\), compare coefficients in
\[
 \prod_{i=1}^n(\lambda-t_i u_i)
 =\det(\lambda I-C_s)
 =\sum_{K\subseteq I_n}(-1)^{|K|}\lambda^{n-|K|}t_K\Delta_K ,
\]
where \(\Delta_\varnothing=1\). Dividing by the leading weight at
each degree gives
\begin{equation}\label{eq:polynomial}
 \sum_{|K|=j}\frac{t_K}{t_{I_j}}(u_K-\Delta_K)=0,\qquad
 \frac{t_K}{t_{I_j}}=\prod_{h=1}^j\prod_{p=h}^{k_h-1}z_p
 \quad(K=\{k_1<\cdots<k_j\}).
\end{equation}
The weight has degree \(\sum_h(k_h-h)\), zero only for \(I_j\)
and one only for \(I'_j\) when \(j<n\). Every positive \(z\)
determines a unique \(s\in\fa\). Positivity of the eigenvalues gives
\[
 0<\sum_{|K|=j}\frac{t_K}{t_{I_j}}\Delta_K
 \longrightarrow \Delta_j\ne0
 \quad (z\to0)
\]
by Lemma~\ref{lem:minors}. Thus all \(\Delta_j>0\).
At \(z=0\) the system and its Jacobian in \(u\) satisfy
\[
 u_{I_j}^0=\Delta_j,\qquad
 u_j^0=\frac{\Delta_j}{\Delta_{j-1}},\qquad
 \left.\partial_{u_l}u_{I_j}\right|_{u^0}=
 \begin{cases}\Delta_j/u_l^0&l\le j,\\0&l>j.\end{cases}
\]
The diagonal entries are \(\Delta_{j-1}\), so the implicit function
theorem gives \(u(z,B)\) analytic for unrestricted nearby \(B\).
For small positive \(z\),
\(0<t_{j+1}u_{j+1}/(t_ju_j)=z_j u_{j+1}/u_j<1\).
Hence \(f_j=\log u_j\) in the ordered spectrum.

For \(j<n\), \eqref{eq:polynomial} now gives
\[
 \begin{aligned}
 u_{I_j}
 &=\Delta_j+z_j\left(\Delta_{I'_j}
         -\frac{\Delta_{j-1}\Delta_{j+1}}{\Delta_j}\right)
           +O(\norm{z}^2),\\
 \sum_{i\le j}f_i
 &=\log\Delta_j+
 \frac{\Delta_j\Delta_{I'_j}-\Delta_{j-1}\Delta_{j+1}}{\Delta_j^2}
 z_j+O(\norm{z}^2).
 \end{aligned}
\]
Indeed \(u^0_{I'_j}=u^0_{I_{j-1}}u^0_{j+1}\).
Eliminating the first \(j-1\) pivots of \(B_{I_{j+1},I_{j+1}}\)
leaves a block \(\left(\begin{smallmatrix}a&b\\c&d\end{smallmatrix}\right)\), so
\[
 \Delta_j\Delta_{I'_j}-\Delta_{j-1}\Delta_{j+1}
 =\Delta_{j-1}^2\big(ad-(ad-bc)\big)
 =\det B_{I_j,I'_j}\det B_{I'_j,I_j}\ne0 .
\]
Taking successive differences, with \(\sum_i f_i=\log\det B\),
proves \eqref{eq:exp}.
\end{proof}

\subsection{Differentiating the eigenvalues}
The expansion also controls the spectral projections, which need
not be orthogonal. We use the Euclidean inner product on \(\fa\)
and write \(D_s y\) for differentiation on this space.

\begin{lemma}\label{lem:projectors}
Each \(\Pi_j(C_s)\) extends analytically in \(z\) to a neighborhood
of zero. For \(w\in\fa\),
\begin{equation}\label{eq:proj}
 \diag\Bigl(\sum_j w_j\Pi_j(C_s)\Bigr)
       =(D_s y(s,B))^{\trans}w,\qquad
 D_s y(s,B)\longrightarrow I \quad(z\to0).
\end{equation}
\end{lemma}

\begin{proof}
Choose local analytic right and left eigenvectors with
\(Cv_j=\lambda_jv_j\), \(\eta_jC=\lambda_j\eta_j\) and
\(\eta_jv_j=1\). Then \(\Pi_j=v_j\eta_j\) and
\[
 \dot\lambda_j=\eta_j\dot C v_j+
    \eta_j(C-\lambda_jI)\dot v_j=\eta_j\dot C v_j.
\]
Consequently
\begin{equation}\label{eq:eigen}
 \dot C\in\{HC,CH\}
 \quad\Longrightarrow\quad
 \frac{\dot\lambda_j}{\lambda_j}=\eta_jHv_j=\tr(\Pi_j(C)H).
\end{equation}
For the matrix unit \(E_{pq}\) vary \(B\) by \(e^{tE_{pq}}B\).
Lemma~\ref{lem:exp} gives the analytic extension
\[
 (\Pi_j(C_s))_{qp}=\tr(\Pi_j(C_s)E_{pq})
                  =D_B f_j(z,B)[E_{pq}B].
\]
Varying \(s\) in direction \(v\in\fa\) gives \(\dot C_s=C_s\Diag(v)\), so
\[
 \ip{w}{D_s y[v]}
 =\sum_j w_j\tr(\Pi_j(C_s)\Diag(v))
 =\ip{\diag\Bigl(\sum_jw_j\Pi_j(C_s)\Bigr)}{v}.
\]
The diagonal vector has sum \(\sum_jw_j=0\), proving the first
identity. Since \(D_sz_j[v]=-z_j\ip{r_j}{v}\), \eqref{eq:exp} gives

\begin{equation}\label{eq:derexp}
 D_s y(s,B)[v]=v-\sum_{j=1}^{n-1} c_j z_j\ip{r_j}{v} r_j
                      +O(\norm{z}^2\norm{v}).
\end{equation}
Here \(z_j\partial_{z_j}\) preserves the degree of every monomial
it does not annihilate.
\end{proof}

\section{The span of simultaneous spectra}\label{sec:span}

The expansion of Section~\ref{sec:expansion} will now be applied
to a finite collection of characters. Each character has its own
eigenvalue gaps, but the same integer twist time governs all the
exponential rates. Equal rates can therefore combine contributions
from different positions and different characters. We organize
these contributions by linear functionals on the span of the
simultaneous spectra.

For a configuration \(Z=(X_1,\ldots,X_r)\in\M^r\), with
\(r\ge1\), let \(\G\) act diagonally, meaning
\(GZ=(GX_1,\ldots,GX_r)\) with the same \(G\) in each factor.
Put
\[
 \xx_\gamma(Z)=(x_\gamma(X_1),\ldots,x_\gamma(X_r)),\qquad
 U=\Span_{\R}\{\xx_a(GZ):G\in\G\}\subset\fa^r.
\]
The subspace \(U\) is constant along the orbit. For every oriented
nonseparating simple curve \(\gamma\), take \(v\in\Mod(S)\) with
\(v^{-1}a=\gamma\). By \eqref{eq:action},
\[
 \{\xx_\gamma(GZ):G\in\G\}=\{\xx_a(vGZ):G\in\G\}
                          =\{\xx_a(GZ):G\in\G\}.
\]
We write \(A(X_i),B(X_i)\) for the lifts on the first handle of \(X_i\).

\begin{proposition}\label{prop:span}
Suppose that the classes \(\dual{X_i}\) are pairwise distinct.
If \(U_i\) is the projection of \(U\) onto the \(i\)-th factor,
identified with the corresponding coordinate subspace in the
direct sum, then
\begin{equation}\label{eq:split}
 U=\bigoplus_{i=1}^r U_i,\qquad
 \princ\in U_i,\qquad X_i\ne\tau X_i\ \Longrightarrow\ U_i=\fa.
\end{equation}
\end{proposition}

\subsection{Relations among adjacent gaps}
For \(h=(i,j)\), \(1\le i\le r,\ 1\le j<n\), let \(\mathbf r_h\)
denote \(r_j\) in factor \(i\) and zero elsewhere. Give \(\fa^r\)
the product Euclidean structure and label each position by
\[
 g_h=g_{i,j}=\pr_U\mathbf r_h,\qquad
 \mathcal B=\{g_h:h=(i,j)\}.
\]
Here \(\pr_U\) is orthogonal projection onto \(U\). The set
\(\mathcal B\) contains each distinct label only once, even when
several positions share it. The distinct labels span \(U\). Indeed
\[
 v=\sum_{i,j}\omega_j(v_i)\mathbf r_{i,j}
 \quad(v\in\fa^r),\qquad
 \ip{g_{i,j}}{v}=\alpha_j(v_i)\quad(v\in U).
\]
Thus two positions have the same label precisely when their gaps
agree throughout \(U\). Every label pairs positively with \(\xx_a(GZ)\).

\begin{lemma}\label{lem:generic}
There is a fixed word \(G(t)\) with \(G(0)=1\) and a sequence \(t_\ell\to0\)
such that \(x=\xx_a(G(t_\ell)Z)\) satisfies
\begin{equation}\label{eq:generic}
 \ip{u}{x}=\sum_h m_h \ip{g_h}{x}\quad\Longrightarrow\quad
 u=\sum_h m_h g_h
 \qquad (u\in\mathcal B,\ m_h\in\Z_{\ge0}).
\end{equation}
\end{lemma}

\begin{proof}
Choose a basis of \(U\) from the defining orbit spectra and concatenate
words realizing its members, giving each factor a separate time.
Setting all the other words to the identity recovers each chosen
spectrum. Hence any nonzero linear form on \(U\), evaluated on
\(\xx_a(G(t)Z)\), gives a nonzero analytic function of \(t\).
On a neighborhood of zero the gaps lie in \([\epsilon,R]\) with
\(\epsilon>0\). Writing \(x(t)=\xx_a(G(t)Z)\), we have
\[
 \ip{u}{x(t)}=\sum_h m_h\ip{g_h}{x(t)}
 \quad\Longrightarrow\quad \sum_hm_h\le R/\epsilon.
\]
For the finitely many nonzero vectors \(u-\sum_hm_hg_h\) in this
range, the corresponding zero sets have empty interior by the
identity theorem. Their union is closed and nowhere dense, so its
complement contains a sequence converging to zero.
\end{proof}

We will twice use the following elementary observation about asymptotic
expansions.

\begin{lemma}\label{lem:compare}
Suppose \(v_m\) lies in a fixed linear subspace \(V\) of a
finite-dimensional real vector space and
\[
 v_m=\sum_{\lambda\in L} e^{-m\lambda}P_\lambda(m)
       +o(e^{-mR})\qquad (m\to+\infty,\ m\in\Z),
\]
where \(L\subset[0,R]\) is finite and the \(P_\lambda\) are
vector-valued polynomials. Then all their coefficients belong to \(V\).
\end{lemma}

\begin{proof}
Let \(\pi\) be the quotient map modulo \(V\). If \(\lambda\) is
the smallest rate with \(\pi P_\lambda\ne0\), then
\[
 0=e^{m\lambda}\pi v_m
  =\pi P_\lambda(m)+\sum_{\mu>\lambda}e^{-m(\mu-\lambda)}\pi P_\mu(m)
    +o(1)=\pi P_\lambda(m)+o(1).
\]
A nonzero polynomial cannot tend to zero at infinity.
\end{proof}

For \(z_h=e^{-m\ip{g_h}{x}}\) with \(0<\epsilon\le\ip{g_h}{x}\le R\),
Taylor expansion of analytic coefficients through degree \(N\) suffices,
since for each fixed \(l\ge0\)
\[
 \prod_h z_h^{m_h}=\exp\Bigl(-m\sum_hm_h\ip{g_h}{x}\Bigr),\qquad
 m^l\norm{z}^{N+1}=o(e^{-mR})\quad\text{if }(N+1)\epsilon>R.
\]
Group monomials of equal rate and discard rates greater than \(R\).

Call \(u\in\mathcal B\) indecomposable if it is not a sum of two or
more members of \(\mathcal B\), with repetitions allowed. Every member
is a sum of indecomposable ones, since pairing with \(\xx_a(Z)\)
strictly decreases at every proper decomposition and takes only
finitely many values on \(\mathcal B\).

\begin{lemma}\label{lem:coeff}
Let \(Z'\in\G Z\) be such that \(x=\xx_a(Z')\) satisfies
\eqref{eq:generic}. For \(h=(i,j)\) let \(c_h\) be the coefficient
\eqref{eq:cross} for the \(i\)-th entry of \(Z'\).
If \(u\in\mathcal B\) is indecomposable, then
\begin{equation}\label{eq:q}
 q_u=\sum_{h:g_h=u}c_h \mathbf r_h
       \quad\text{is a nonzero multiple of }u .
\end{equation}
\end{lemma}

\begin{proof}
Apply Lemma~\ref{lem:exp} to \(B(X'_i)A(X'_i)^m\) in each factor of
\(Z'=(X'_1,\ldots,X'_r)\). With \(z_h=e^{-m\ip{g_h}{x}}\) we have
\[
 U\ni\xx_b(P_m Z')-mx
 =\big(f(0,B(X'_i))\big)_{i=1}^r+
    \sum_h c_h z_h\mathbf r_h+O(\norm{z}^2).
\]
A monomial of rate \(\ip{u}{x}\) satisfies
\[
 \sum_h m_h\ip{g_h}{x}=\ip{u}{x}
 \ \stackrel{\eqref{eq:generic}}{\Longrightarrow}\
 \sum_hm_hg_h=u
 \ \Longrightarrow\ \sum_h m_h=1
\]
by indecomposability. Thus Lemma~\ref{lem:compare} places the
coefficient \(q_u\) in \(U\). Linear independence of the \(\mathbf r_h\)
and \eqref{eq:cross} give
\[
 0\ne q_u=\pr_U q_u=\sum_{h:g_h=u}c_h g_h
           =\Bigl(\sum_{h:g_h=u}c_h\Bigr)u.\qedhere
\]
\end{proof}

\begin{lemma}\label{lem:basis}
Every \(u\in\mathcal B\) is indecomposable, and \(\mathcal B\) is a
basis of \(U\).
\end{lemma}

\begin{proof}
Write \(\operatorname{supp}(u)\) for the set of indices with
nonzero coefficients in the basis \((\mathbf r_h)_h\).
Lemmas~\ref{lem:generic} and~\ref{lem:coeff} give
\[
 \operatorname{supp}(u)=\{h:g_h=u\}
 \qquad(u\text{ indecomposable}).
\]
These vectors span \(U\) and have disjoint supports. If \(g_{i,j}\)
were decomposable, the coefficient \(\omega_j(v_i)\) would vanish
for every \(v\in U\). Yet for \(x=x_a(X_i)\),
\[
 n\omega_j(x)=\sum_{p\le j<q}(x_p-x_q)>0.
\]
Thus every label is indecomposable, and disjointness gives independence.
\end{proof}

\subsection{The order of the projected gaps}
The preceding lemmas identify a basis of \(U\) whose vectors have
disjoint supports in the adjacent-root coordinates. To pass from
this basis to the individual character factors, we must determine
how the supports are arranged along the ordered spectra. The
inner products of distinct labels encode their adjacency, leading
to a classification of the possible strings.

For each
\(i\) consider the string \(g_{i,1}\cdots g_{i,n-1}\), that is,
the ordered sequence of projected gap labels. At an occurrence
of a label \(v\ne u\), count the consecutive \(u\)'s immediately to
the left and immediately to the right, adding the two counts.

\begin{lemma}\label{lem:counts}
This count \(N_{uv}\) is independent of the occurrence of \(v\), and
\[
 N_{uv}=-\frac{2\ip{u}{v}}{\norm{u}^2},\qquad N_{uv}N_{vu}<4 .
\]
\end{lemma}

\begin{proof}
In factor \(i\) put \(s_j=\omega_j(u_i)\), with \(s_0=s_n=0\).
By \eqref{eq:q} and Lemma~\ref{lem:basis}, \(s_j=0\) unless position
\(j\) is labeled \(u\). At each position
\[
 2s_j-s_{j-1}-s_{j+1}=\ip{\mathbf r_{i,j}}{u}=\ip{g_{i,j}}{u}.
\]
For a maximal run of \(u\) at \(a+1,\ldots,a+L\), the boundary
values \(s_a,s_{a+L+1}\) vanish. Taking second differences gives
\[
 s_{a+h}=\tfrac12\norm{u}^2 h(L+1-h)\quad(1\le h\le L).
\]
Uniqueness follows since the difference of two solutions is affine
with zero boundary values. At a position labeled \(v\), adjacent
runs of lengths \(L_-,L_+\) therefore give
\[
 \ip{v}{u}=-\tfrac12\norm{u}^2(L_-+L_+),\qquad
 N_{uv}N_{vu}=\frac{4\ip{u}{v}^2}{\norm{u}^2\norm{v}^2}<4
\]
by strict Cauchy--Schwarz and Lemma~\ref{lem:basis}.
\end{proof}

\begin{lemma}\label{lem:strings}
Two strings sharing a label agree up to reversal. A string with a
repeated label is a palindrome.
\end{lemma}

\begin{proof}
Join distinct labels when they occur next to each other. By
Lemma~\ref{lem:counts}, every occurrence of a label must be adjacent
to each of its neighbors in this graph. Thus a string visits its
entire connected component. Each vertex has degree at most two, and
the first label has degree at most one, so the component is a path
or a single vertex. In the single-vertex case each string in the component consists
of \(n-1\) copies of the same label.

Let the path have \(l\ge3\) vertices \(A_1,\ldots,A_l\), numbered
from the initial label. Interior vertices must be flanked by their
two distinct neighbors. End runs of a string have length one and
an interior run of an endpoint has length at most two. Thus the
first passage is \(A_1\cdots A_l\), with
\(N_{A_1 A_2}=N_{A_2 A_1}=1\). Any turn at \(A_1\) would double one
of these counts. Writing \(\sigma=A_1\cdots A_{l-1}\) and \(\sigma^{\mathrm{rev}}\)
for its reversal, the possibilities are
\[
\begin{array}{c@{\qquad}c@{\qquad}c}
 \text{string} & \text{length}
   &(N_{A_{l-1} A_l},N_{A_l A_{l-1}})\\
 \midrule
 \sigma A_l&l&(1,1)\\
 \sigma A_l \sigma^{\mathrm{rev}}&2l-1&(2,1)\\
 \sigma A_l A_l \sigma^{\mathrm{rev}}&2l&(1,2)
\end{array}
\]
The counts determine the turning end whenever a turn occurs.
The two returning strings are palindromes.

If the path has two vertices, call the initial label \(A\) and the
other \(B\). End runs have length one and interior runs have length
at most two. Put \(p=N_{BA}\), \(q=N_{AB}\). The first \(B\)-run has
length \(p\le2\), and \(1\le pq<4\). The possibilities are
\[
\begin{array}{c@{\qquad}cccc}
 (p,q)&(1,1)&(1,2)&(2,1)&(1,3)\\
 \midrule
 \text{string}&AB&ABA&ABBA&ABAABA
\end{array}
\]
For \(p=1\), the first \(B\) is followed by \(q-1\) copies
of \(A\). This ends the string if \(q\le2\). For \(q=3\), the second
of the two \(A\)'s requires a single \(B\), which in turn requires
one last \(A\). For \(p=2\) we have \(q=1\), forcing \(ABBA\).
Starting at \(B\) interchanges \(p,q\). The cases \((1,2)\) and
\((2,1)\) have different lengths, while \((3,1)\) is impossible.
Since every string has length \(n-1\), only \(AB\) admits both
orders.
\end{proof}

\begin{proof}[Proof of Proposition~\ref{prop:span}]
Since \(\alpha_j\circ\op=\alpha_{n-j}\) and the \(\alpha_j\)
form a basis of \(\fa^*\), Lemma~\ref{lem:strings} gives
\[
 \text{a label shared by factors }i,l
 \ \Longrightarrow\
 \exists\,\epsilon\in\{0,1\}\quad
 v_i=\op^\epsilon v_l\quad(v\in U).
\]
Taking \(v=\xx_\gamma(Z)\) and using \eqref{eq:op} yields
\[
 x_\gamma(X_i)=x_\gamma(\tau^\epsilon X_l)
 \quad\text{for every oriented nonseparating simple curve }\gamma.
\]
Equality of the first coordinates implies equality of spectral radii.
By the simple length rigidity theorem \cite[Theorem~1.1]{BCL},
\(X_i=\tau^\epsilon X_l\), so \(i=l\). This is where we use \(g\ge3\).

By \eqref{eq:q} every basis vector is now supported in one factor,
giving \(U=\bigoplus_i U_i\). A repeated label makes its string
palindromic, so the same argument with \(l=i,\epsilon=1\) yields
\(X_i=\tau X_i\). Otherwise the \(n-1\) labels of that factor
are independent and \(U_i=\fa\).

Finally, Lemma~\ref{lem:basis} gives a unique \(w\in U\) with
\(\ip{u}{w}=1\) for all \(u\in\mathcal B\). Thus
\[
 \alpha_j(w_i)=\ip{g_{i,j}}{w}=1
 \quad(1\le j<n)\quad\Longrightarrow\quad w_i=\princ .
\]
This proves \eqref{eq:split}.
\end{proof}

\section{Independent spectral variations}\label{sec:velocities}

Proposition~\ref{prop:span} describes a linear span of values. We now
show that every vector in this span is a spectral derivative at the
given configuration. Spectral values are vectors in the fixed space
\(\fa^r\), whereas derivatives of configurations live in the
tangent space of \(\M^r\). To relate them, consider the subspace
of tangent directions generated by the velocities of conjugated
twist flows:
\begin{equation}\label{eq:E}
 E_Z=\Span_{\R}\left\{
 \left.\frac{\dd}{\dd t}\right|_{t=0}G^{-1}D_\nu^tGZ:
   G\in\G,\ 1\le\nu\le q\right\}\subset T_Z\M^r.
\end{equation}
For \(H_l(t)=G_l^{-1}D_{\nu_l}^{t}G_l\), the chain rule gives
\[
 \left.\frac{\dd}{\dd t}\right|_0
 H_s(c_st)\cdots H_1(c_1t)Z
 =\sum_{l=1}^s c_l\left.\frac{\dd}{\dd t}\right|_0 H_l(t)Z.
\]
Thus one parameterized word realizes any given vector of \(E_Z\).
For \(H\in\G\), replacing \(G\) by \(GH^{-1}\) in \eqref{eq:E} gives

\begin{equation}\label{eq:inv}
 \dd H_Z(E_Z)=E_{HZ}.
\end{equation}
In particular the dimension of \(E_Z\) is constant along the orbit.

\begin{proposition}\label{prop:diff}
For every configuration \(Z\) one has \(\dd\xx_a|_Z(E_Z)=U\).
\end{proposition}

\subsection{Velocities of conjugated flows}
The basic real twists use the logarithm of the cutting holonomy
as their infinitesimal multiplier. Conjugating one twist by a
large integral power of the other introduces the spectral
projections from Section~\ref{sec:expansion}. We will extract
diagonal multiplier directions from the quadratic terms in the
large twist parameter.

For \(w=(w_i)\in\fa^r\), let \(V_Z(w)\) be the velocity obtained by
fixing the \(A(X_i)\) and the remaining handles and replacing each \(B(X_i)\)
by
\[
 B(X_i)\exp\Bigl(t\sum_j w_{i,j}\Pi_j(A(X_i))\Bigr).
\]
The exponent in each factor commutes with \(A(X_i)\) and
has trace zero because \(\sum_j w_{i,j}=0\). These paths
therefore preserve the relations and the determinants. Their velocities depend analytically
on \(Z\) and linearly on \(w\). We show that \(V_Z(w)\) belongs to \(E_Z\)
for every \(w\in U\) by computing a coefficient of a conjugated flow.

\begin{lemma}\label{lem:quad}
In a single factor take the ordered eigenbasis of \(A\), write
\(x=x_a(X)\), and put \(z_j=e^{-m\alpha_j(x)}\) for a positive
integer \(m\). The velocity of \(P_{-m}Q_tP_m\) at \(t=0\), before
normalization, has the form
\[
 (\dot A,\dot B)=m^2\bigl(0,B\Diag(v(z))\bigr)+mW_1(z)+W_0(z),
\]
where \(W_1,W_0,v\) are analytic at zero and
\begin{equation}\label{eq:v}
 v(z)=-x+\sum_{j=1}^{n-1} c_j z_j\alpha_j(x)r_j+O(\norm{z}^2).
\end{equation}
\end{lemma}

\begin{proof}
Write \(L=\log(BA^m)\), \(\lambda_j=e^{x_j}\). Then
\[
 \begin{aligned}
 P_{-m}Q_tP_m(A,B)&=(Ae^{tL},BA^m(e^{-tL}A^{-1})^m),\\
 \left.\frac{\dd}{\dd t}\right|_{0}(e^{-tL}A^{-1})^m
 &=-\sum_{h=0}^{m-1}A^{-h}L A^{-(m-h)} .
 \end{aligned}
\]
Changing indices to \(p=m-h\) yields
\begin{equation}\label{eq:velocity}
 \dot A=AL,\qquad B^{-1}\dot B=-\sum_{p=1}^{m} A^p L A^{-p}.
\end{equation}
Since \(L\) commutes with \(BA^m\), we have \(A^mLA^{-m}=B^{-1}LB\).
Summing the geometric progression in \eqref{eq:velocity} gives
\[
 \begin{aligned}
 \diag(B^{-1}\dot B)&=-m\diag L,\\
 (B^{-1}\dot B)_{ij}
 &=-L_{ij}\sum_{p=1}^m(\lambda_i/\lambda_j)^p
 =-\frac{\lambda_i}{\lambda_i-\lambda_j}(B^{-1}LB-L)_{ij}
 \quad(i\ne j).
 \end{aligned}
\]

By Lemmas~\ref{lem:exp} and \ref{lem:projectors},
\[
 L=m\sum_j x_j\Pi_j(C_{mx})+\sum_j f_j(z,B)\Pi_j(C_{mx}),
\]
with both sums analytic in \(z\). Only \(-m\diag L\) contributes
to degree two in \(m\). By \eqref{eq:proj} and \eqref{eq:derexp},
\[
 v(z)=-\diag\Bigl(\sum_jx_j\Pi_j(C_{mx})\Bigr)
 =-(D_sy(mx,B))^{\trans}x
 =-x+\sum_j c_jz_j\alpha_j(x)r_j+O(\norm{z}^2).
 \qedhere
\]
\end{proof}

In the preceding calculation, the matrices \(A,B\) and the
spectrum \(x\) are fixed as \(m\) tends to infinity; the velocity
is taken at \(t=0\) for each \(m\). Thus the analytic coefficients
in the expansion can be compared at a fixed configuration. The
quadratic coefficient is the one used in the following lemma.

\begin{lemma}\label{lem:directions}
For every \(Z\) and every \(w\in U\), one has \(V_Z(w)\in E_Z\).
\end{lemma}

\begin{proof}
First assume \(x=\xx_a(Z)\) satisfies \eqref{eq:generic}. Apply
Lemma~\ref{lem:quad} in all factors, with the same \(m\).
For each \(u\in\mathcal B\), the coefficient of
\(m^2 e^{-m \ip{u}{x}}\) comes exactly from the positions \(g_h=u\)
in \eqref{eq:v}, by Lemma~\ref{lem:basis} and \eqref{eq:generic}.
At \(t=0\) all paths start at the same tuple. Thus normalization
applies the same differential \(\dd N\) to every coefficient,
sending \((0,B\Diag(w_i))\) in each factor to the corresponding
entry of \(V_Z(w)\). Neither \(mW_1\) nor \(W_0\) contributes to
degree two. The coefficient in the normalized velocity is
\[
 V_Z\Bigl(\sum_{h:g_h=u}c_h\ip{g_h}{x}\mathbf r_h\Bigr)
 =\ip{u}{x}V_Z(q_u)\in E_Z
\]
by \eqref{eq:E} and Lemma~\ref{lem:compare}. Since
\(\ip{u}{x}>0\) and \(q_u\in\R u\setminus\{0\}\) by \eqref{eq:q},
Lemma~\ref{lem:basis} gives \(V_Z(U)\subset E_Z\).

For arbitrary \(Z\), choose \(Z_\ell=G(t_\ell)Z\) as in
Lemma~\ref{lem:generic}. For fixed \(w\in U\), orbit invariance
of \(U\), \eqref{eq:inv} and analytic dependence give
\[
 E_Z\ni\dd(G(t_\ell)^{-1})_{Z_\ell}V_{Z_\ell}(w)
      \longrightarrow V_Z(w).
\]
The subspace \(E_Z\) is closed.
\end{proof}

\subsection{From diagonal multipliers to spectral derivatives}
\begin{proof}[Proof of Proposition~\ref{prop:diff}]
The inclusion \(\dd\xx_a|_Z(E_Z)\subset U\) follows by differentiating
the paths in \eqref{eq:E}. For the reverse inclusion interchange
\(A\) and \(B\), and \(P\) and \(Q\), in Lemmas~\ref{lem:quad}
and~\ref{lem:directions}. Indeed the \(b\)-spectra span the same \(U\),
Lemma~\ref{lem:minors} is symmetric, and the expansion for \(AB^m\)
uses \(\xx_a(Q_mZ)\in U\). Thus the argument with \(Q_{-m}P_tQ_m\)
gives the multipliers of \(A\) diagonal in the eigenbasis of \(B\).

Apply this assertion at \(P_mZ\) to \(w\in U\) and pull the velocity
back by \(P_{-m}\). By \eqref{eq:inv} it belongs to \(E_Z\).
Before normalization, \(P_{-m}\) leaves the first matrix unchanged,
so in each factor
\[
 \dot A(X_i)=A(X_i)\sum_j w_{i,j}\Pi_j(B(X_i)A(X_i)^m).
\]
In the ordered eigenbasis of \(A(X_i)\), \(\Pi_h(A(X_i))=E_{hh}\).
Since normalization preserves eigenvalues, \eqref{eq:eigen} and
\eqref{eq:proj} give
\[
 \begin{aligned}
 \dd\xx_a|_Z(E_Z)&\ni
 \left(\diag\Bigl(\sum_j w_{i,j}\Pi_j(B(X_i)A(X_i)^m)\Bigr)\right)_{i=1}^r\\
 &=\Bigl((D_s y(m x_a(X_i),B(X_i)))^{\trans}w_i\Bigr)_{i=1}^r
 \longrightarrow w .
 \end{aligned}
\]
The image is a closed linear subspace, proving the reverse inclusion.
\end{proof}

\section{A uniform family of twist parameters}\label{sec:parameters}
The space \(E_Z\) was defined using all conjugated twist flows.
For the finite rigidity argument we need a single word, chosen
uniformly for configurations of bounded size. Repeated rounds of
the generating flows first produce the required rank. Repeating
these rounds in blocks then gives the codimension estimate for
the exceptional parameter set.

\subsection{Stabilization of the rank}

Let \(R(s)=D_q^{s_q}\cdots D_1^{s_1}\) for \(s\in\R^q\).
We call this composition one round: it uses every flow in the
fixed list exactly once, with independent times. For fixed
\(Z\in\M^r\) set
\[
 \Psi_N(t_1,\ldots,t_N)=R(t_N)\cdots R(t_1)Z,\qquad
 b_N=\max_{t\in\R^{Nq}}\operatorname{rank}(\dd\Psi_N)_t ,
\]
where \(t=(t_1,\ldots,t_N)\) and each \(t_j\in\R^q\). If \(\xi_\nu\) generates \(D_\nu\), the
column corresponding to a time \(u\) in \(K D_\nu^uY\) is
\[
 \partial_u(KD_\nu^uY)
 =\dd K_{D_\nu^uY}\big(\xi_\nu(D_\nu^uY)\big)\in E_{KD_\nu^uY}
\]
by \eqref{eq:inv}. Appending a zero round preserves the old columns.
Hence \(0=b_0\le b_1\le\cdots\le\dim E_Z\le rd\).

\begin{lemma}\label{lem:rank}
If \(b_N=b_{N+1}\), then \(b_N=\dim E_Z\). In particular
\(b_{rd}=\dim E_Z\).
\end{lemma}

\begin{proof}
Put \(b=b_N=b_{N+1}\). Near a point of maximal rank the constant
rank theorem gives a \(b\)-dimensional local image \(L\) of \(\Psi_N\).
At \(Y=\Psi_N(t)\in L\), appending a zero round gives
\[
 T_YL=\operatorname{im}(\dd\Psi_N)_t
 \ \subseteq\ \operatorname{im}(\dd\Psi_{N+1})_{(t,0)}
 =T_YL+\Span\{\xi_1(Y),\ldots,\xi_q(Y)\}.
\]
The two images have dimension \(b\), so all \(\xi_\nu\) are tangent
to \(L\). Uniqueness of integral curves implies local invariance
under each flow. For any fixed word \(G(s)\) and \(Y\in L\),
\[
 \left.\frac{\dd}{\dd u}\right|_{0}G(s)^{-1}D_\nu^uG(s)Y\in T_YL
 \qquad(s\text{ near }0).
\]
Projecting to \(T_Y\M^r/T_YL\) gives an analytic function of \(s\)
on the full parameter space, zero near the origin and hence identically
zero. Thus \(E_Y\subset T_YL\) and \(\dim E_Z=\dim E_Y=b\).
If no equality occurs before round \(rd\), then \(rd\le b_{rd}\le rd\).
\end{proof}

\subsection{Exceptional parameter sets}
A set definable in \(\Rexp\) is described by a first-order
formula in the ordered real exponential field, with real
parameters; a function is definable when its graph is definable.
In particular, semialgebraic sets and maps are definable.
O-minimality means that every definable subset of the real line
is a finite union of points and intervals. By Wilkie's theorem
\cite{Wilkie}, \(\Rexp\) has this property.
We use the associated cell decomposition and dimension theorems
\cite[Theorems~2.10 and~3.18, Proposition~3.17]{Coste}.
A cylindrical cell decomposition partitions a definable set
into finitely many cells obtained recursively by taking graphs
of continuous definable functions or open intervals between
such graphs over lower-dimensional cells. The dimension of a cell
is the number of interval coordinates in this construction; the
dimension of a definable set is the maximum of the dimensions of
its cells. Codimension here means the difference between ambient
dimension and the dimension of the subset. Dimension agrees
with manifold dimension on definable submanifolds,
is additive on products and takes the maximum on finite unions.
For a definable map \(\pi:D\to B\) with nonempty domain,
\begin{equation}\label{eq:fiber}
 \dim\pi(D)\le\dim D\le\dim\pi(D)+
 \max_{y\in\pi(D)}\dim\pi^{-1}(y),\qquad \dim\varnothing=-\infty.
\end{equation}
A definable subset of full dimension in an open set has interior.
On a connected open set a definable analytic function \(f\) therefore
satisfies
\[
 f\not\equiv0\quad\Longrightarrow\quad
 \dim f^{-1}(0)\le\dim\operatorname{dom}(f)-1.
\]
All fixed words are definable by Section~\ref{sec:twists}, as are
their parameter derivatives by the limit definition. We apply
this bound to minors of their Jacobians.

Take \(r\le2k\). Group \(2kd\) rounds into one block \(H(s)\), with
\(s\in\R^m\) and \(m=2kdq\). Use \(k\) such blocks and put
\begin{equation}\label{eq:word}
 W(p)=H(s_k)\cdots H(s_1),\qquad
 p=(s_1,\ldots,s_k)\in\R^P,\qquad P=km .
\end{equation}
This word is independent of \(r\) and \(Z\).

\begin{proposition}\label{prop:submersion}
For every \(Z\) as in Proposition~\ref{prop:span} with \(r\le2k\),
there is a definable open set \(\Omega_Z\subset\R^P\) such that
\[
 \dim(\R^P\setminus\Omega_Z)\le P-k
 \quad\text{and}\quad
 p\longmapsto\xx_a(W(p)Z)
 \ \text{is a submersion on }\Omega_Z
\]
with target \(\prod_i(U_i\cap\Cplus)\).
\end{proposition}

\begin{proof}
Write \(b=\dim E_Z\), \(Z_0=Z\) and \(Z_j=H(s_j)Z_{j-1}\).
For each \(Y\in\G Z\), define
\[
 \Sigma_Y=\{s\in\R^m:\operatorname{rank}\dd_s(H(s)Y)<b\}.
\]
Since \(2kd\ge rd\), Lemma~\ref{lem:rank} gives maximum rank
\(b\) at every input \(Y\). For \(b>0\), a nonzero analytic minor
of order \(b\) vanishes on \(\Sigma_Y\), so \(\dim\Sigma_Y\le m-1\).
For \(b=0\) the set is empty.

Let \(B_0\) be a point. The prefixes at which every block fails are
\[
 B_j=\{(s_1,\ldots,s_j):(s_1,\ldots,s_{j-1})\in B_{j-1},
                              \ s_j\in\Sigma_{Z_{j-1}}\}.
\]
These sets are closed and definable by the rank conditions. Projecting
away the last block and applying \eqref{eq:fiber} yields
\[
 \dim B_j\le\dim B_{j-1}+m-1\le j(m-1),\qquad
 \Omega_Z=\R^P\setminus B_k,\qquad\dim B_k\le P-k.
\]
On \(\Omega_Z\) some block has derivative image \(E_{Z_j}\).
By \eqref{eq:inv}, the subsequent blocks send it onto \(E_{Z_k}\),
which contains all parameter derivatives. Therefore
\[
 \operatorname{im}\dd_p\big(\xx_a(W(p)Z)\big)
 =\dd\xx_a|_{Z_k}(E_{Z_k})=U=\bigoplus_i U_i
\]
by Propositions~\ref{prop:diff} and~\ref{prop:span}.
\end{proof}

In particular, if \(D\) is a definable subset of the target of
dimension at most \(\dim U-h\), then
\begin{equation}\label{eq:pullback}
 \dim\{p\in\Omega_Z:\xx_a(W(p)Z)\in D\}\le P-h .
\end{equation}
Each nonempty point fiber on \(\Omega_Z\) has dimension \(P-\dim U\)
by the submersion theorem. The bound in
\eqref{eq:fiber} is therefore
\((\dim U-h)+(P-\dim U)=P-h\). Here \(Z\) is fixed, and the subspaces \(U_i\) are specified by real
bases.

\section{Coincidences of marked data}\label{sec:collision}

Fix \(T=T_c\) and a function \(F\) as in Theorem~\ref{thm:main}.
The purpose of the word \(W(p)\) is to choose the starting curve,
simultaneously for all characters. We first allow its parameters
to be real, so that dimension estimates are available, and then
select integers to recover an actual mapping class.
If \(p\in\Z^P\) and \(W(p)\) acts by the mapping class \(v\), then
for \(\delta=v^{-1}a\) we have
\begin{equation}\label{eq:mark}
 x_{T^j\delta}(X)=x_a(vT^{-j}X).
\end{equation}
Allowing the parameters in \eqref{eq:word} to vary over \(\R^P\),
we study the simultaneous equations
\begin{equation}\label{eq:collision}
 F(x_a(W(p)T^{-j}X))=F(x_a(W(p)T^{-j}Y))
 \qquad(0\le j<k).
\end{equation}

\subsection{Pairs in distinct duality classes}
The configuration for \eqref{eq:collision} is formed from the
two lists of iterates of \(X\) and \(Y\). If the lists meet up to
duality, a spectral coordinate can enter more than one equality.
The graph below records these identifications. Its forest
structure allows the dimension estimate to proceed by removing
one leaf at a time.

\begin{lemma}\label{lem:forest}
Suppose \(\dual{X}\ne\dual{Y}\). Make a vertex for each distinct
duality class occurring among \(\dual{T^{-j}X},\dual{T^{-j}Y}\)
for \(0\le j<k\), and join the two vertices with the same index \(j\).
The resulting graph is a forest (an undirected graph without
cycles) with \(k\) distinct edges.
\end{lemma}

\begin{proof}
Each list has distinct entries by Lemma~\ref{lem:free}. If the lists
are disjoint the assertion follows. Otherwise there is a unique
\(h\in\Z\setminus\{0\}\) such that \(\dual{Y}=\dual{T^{-h}X}\).
Label \(\dual{T^{-l}X}\) by \(l\). The edges join \(j\) to \(j+h\)
and lie in disjoint paths indexed by the residues modulo \(|h|\).
Indeed, along each residue class the map \(l\mapsto l+h\)
is the shift by one on a copy of \(\Z\). Distinct indices
give distinct unoriented edges since exchanging endpoints would
force \(2h=0\). Any finite subgraph of these paths is acyclic.
\end{proof}

\begin{lemma}\label{lem:edges}
If \(\dual{X}\ne\dual{Y}\), the set of parameters satisfying
\eqref{eq:collision} has dimension at most \(P-k\). The bound holds
even if \(F\) at each occurrence in these equations is independently
replaced by either \(F\) or \(F\circ\op\).
\end{lemma}

\begin{proof}
Choose one character \(Z_i\) from each of the \(r\le2k\) vertices of
Lemma~\ref{lem:forest}, and put \(Z=(Z_1,\ldots,Z_r)\).
Since \(W(p)\) is invertible and commutes with \(\tau\), all
identifications are preserved. By \eqref{eq:op}, a vertex contributes
\(F\) or \(F\circ\op\) applied to its spectrum, with the choice allowed
to depend on the incident edge.

Let \(C_i=U_i\cap\Cplus\), \(e_i=\dim U_i\). Each \(C_i\) is
relatively open, convex and contains \(\R_{>0}\princ\) by
\eqref{eq:split}. Since \(\op\princ=\princ\), both functions are
nonconstant on \(C_i\). Hence
\[
 \dim\{x\in C_i:F(\op^\epsilon x)=t\}\le e_i-1
 \quad(\epsilon\in\{0,1\},\ t\in\R).
\]
Write \(D\subset\prod_i C_i\) for the solution set of the edge
equations. For a leaf \(i\) (a vertex of degree one), forgetting its
coordinate maps \(D\)
into the solution set \(D'\) of the smaller forest. Each fiber lies
in one level set at \(i\). Induction from the edgeless case and
\eqref{eq:fiber} give
\[
 \dim D\le\dim D'+e_i-1
 \le \sum_{l\ne i} e_l-(k-1)+e_i-1=\dim U-k .
\]
Apply \eqref{eq:pullback} on \(\Omega_Z\) and
Proposition~\ref{prop:submersion} on its complement.
\end{proof}

\subsection{Dual pairs and the passage to integer times}
\begin{lemma}\label{lem:dual}
If \(Y=\tau X\ne X\) and \(F\circ\op\not\equiv F\), the set of
parameters satisfying \eqref{eq:collision} has dimension at most \(P-k\).
\end{lemma}

\begin{proof}
Use only the configuration \(Z=(T^{-j}X)_{0\le j<k}\). Its entries
are distinct up to duality by Lemma~\ref{lem:free}, and none is
self-dual. Indeed a self-dual \(T^{-j}X\) would give
\(T^{-j}X=T^{-j}\tau X\) and hence \(X=\tau X\).
By Proposition~\ref{prop:span}, every factor \(U_i\)
equals \(\fa\). Commutation with \(\tau\) makes \eqref{eq:collision}
equivalent to \(\xx_a(W(p)Z)\in K^k\), where
\[
 K=\{x\in\Cplus:F(x)-F(\op x)=0\}.
\]
The analytic difference is not identically zero on the connected
chamber, so \(\dim K\le n-2\). Thus \(K^k\) has codimension at least
\(k\) in \((\Cplus)^k\). Apply \eqref{eq:pullback} and
Proposition~\ref{prop:submersion} as before.
\end{proof}

We now pass from the dimension bounds for real parameters to
integral times. Cylindrical cell decomposition controls the
number of integer points in a definable exceptional set through
the interval coordinates of its cells.

\begin{lemma}\label{lem:integer}
If \(B\subset\R^P\) is definable and \(\dim B<P\), then
\[
 \#\bigl(B\cap\{1,\ldots,N\}^P\bigr)=O_B(N^{P-1}).
\]
\end{lemma}

\begin{proof}
Take a cylindrical cell decomposition adapted to \(B\)
\cite[Theorem~2.10]{Coste}. On a cell \(C\subset B\), projection to
its \(\dim C\) interval coordinates is injective, since each graph
coordinate is determined by the preceding ones. Hence
\[
 \#(B\cap\{1,\ldots,N\}^P)
 \le\sum_{C\subset B}N^{\dim C}
 \le\#\{C:C\subset B\}\,N^{P-1}.\qedhere
\]
\end{proof}

\begin{proof}[Proof of Theorem~\ref{thm:main}]
Assume \(\mathcal F\ne\varnothing\), the empty case being immediate. For each \(F\in\mathcal F\), let
\[
 D_F=\begin{cases}
 \{(X,Y)\in\M^2:Y\ne X\} & \text{if }F\circ\op\not\equiv F,\\
 \{(X,Y)\in\M^2:Y\notin\dual{X}\} & \text{if }F\circ\op\equiv F .
 \end{cases}
\]
The set \(B_F\subset\R^P\times D_F\) of triples \((p,X,Y)\)
satisfying \eqref{eq:collision} is definable, since \(W\) is a
fixed word and each \(T^{-j}\) is a fixed change of marking.
Lemmas~\ref{lem:edges} and~\ref{lem:dual} bound each fiber over
\(D_F\). Since \(\dim D_F\le2d\) by Proposition~\ref{prop:model}, for \(B=\bigcup_{F\in\mathcal F}\pr_p B_F\), \eqref{eq:fiber}
gives
\[
 \dim B\le\max_{F\in\mathcal F}\dim B_F
 \le 2d+(P-k)=P-1 .
\]
Lemma~\ref{lem:integer}
yields
\[
 \#\bigl(\{1,\ldots,N\}^P\setminus B\bigr)
 =N^P-O_B(N^{P-1})>0\qquad(N\text{ sufficiently large}).
\]
Choose such a \(p\), let \(v\) realize \(W(p)\), and set
\(\delta=v^{-1}a\). By \eqref{eq:mark}, for every \(F\in\mathcal F\),
\[
 \Phi_{F,c,\delta}(X)=\Phi_{F,c,\delta}(Y)
 \quad\Longrightarrow\quad (X,Y)\notin D_F.
\]
The reverse implication follows from \eqref{eq:op}.
\end{proof}

\section{Consequences for marked spectra}\label{sec:applications}
We apply the criterion of Theorem~\ref{thm:main} to several
families of measurements. In particular, to identify the possible
fibers, it suffices to check nonconstancy on the principal ray
and invariance under opposition, rather than to repeat the twist
construction.

\subsection{Linear measurements and their scalar transforms}

Since the adjacent differences determine a zero-sum vector,
each \(L\in\fa^*\) has a unique expression
\(L=\sum_{i=1}^{n-1}a_i\alpha_i\). In these coordinates

\begin{equation}\label{eq:linear}
 L(t\princ)=t\sum_i a_i,\qquad
 L\circ\op=\sum_i a_{n-i}\alpha_i .
\end{equation}
If the coefficients sum to zero, the full marked data are constant
on the principal locus. Otherwise the fibers on a suitable segment
are duality classes when \(a_i=a_{n-i}\) for every \(i\), and singletons
in all other cases. This statement holds simultaneously for any
prescribed finite list of forms.

\begin{corollary}\label{cor:transform}
Suppose \(L\in\fa^*\) satisfies \(L(\princ)\ne0\), and
\(f:L(\Cplus)\to\R\) is nonconstant, definable and real analytic.
Then \(f\circ L\) has the same fiber classification as \(L\)
on a common segment as in Theorem~\ref{thm:main}.
\end{corollary}
\begin{proof}
The open interval \(L(\Cplus)\) contains the half-line
\(L(\princ)\R_{>0}\), on which \(f\) is nonconstant by analyticity.
If \(L\circ\op=cL\), evaluation at \(\princ\) gives \(c=1\).
Consequently
\[
 L\circ\op\ne L\quad\Longrightarrow\quad
 \operatorname{rank}(L,L\circ\op)=2
 \quad\Longrightarrow\quad
 (L,L\circ\op)(\Cplus)\supset I\times J
\]
for nonempty open intervals \(I,J\).
Invariance of \(f\circ L\) would imply \(f(s)=f(t)\) on \(I\times J\),
contradicting analyticity and nonconstancy. If \(L\circ\op=L\),
invariance is immediate. Apply Theorem~\ref{thm:main} to
\(\{L,f\circ L\}\).
\end{proof}

\subsection{Translation lengths and the basic spectral measurements}

\begin{lemma}\label{lem:metric}
Equip the symmetric space \(\SL_n(\R)/\SO(n)\), where
\(\SO(n)\) is the special orthogonal group, with the invariant
Riemannian metric induced by the Frobenius norm on symmetric
trace-zero matrices. The translation length of a holonomy with
logarithmic spectrum \(x\) is \(\norm{x}_2\).
\end{lemma}

\begin{proof}
Conjugate the positive lift to \(D=\Diag(e^{x_1},\ldots,e^{x_n})\)
by a determinant-one change of basis. Gram--Schmidt on rows from
last to first gives each coset a unique smooth upper triangular
representative \(R\) with positive diagonal. Put \(z(R)=(\log R_{jj})_j\).
Here the Frobenius norm of a real matrix \(H\) is
\(\norm{H}_{\mathrm F}=(\tr(H^{\trans}H))^{1/2}\).
The symmetric part of \(R^{-1}\dot R\) represents the tangent vector
after left translation to the identity coset. Thus
\[
 \begin{aligned}
 \operatorname{speed}(R\SO(n))
 &=\left\|\tfrac12\big(R^{-1}\dot R+(R^{-1}\dot R)^{\trans}\big)
          \right\|_{\mathrm F}\\
 &\ge\norm{\diag(R^{-1}\dot R)}_2=\norm{\dot z(R)}_2 .
 \end{aligned}
\]
Since \(z(DR)=x+z(R)\), integration along a joining path gives
\[
 \operatorname{dist}(R\SO(n),DR\SO(n))
 \ge\norm{z(DR)-z(R)}_2=\norm{x}_2 .
\]
The path \(D^t\SO(n)\), \(0\le t\le1\), has constant speed
\(\norm{\Diag(x)}_{\mathrm F}=\norm{x}_2\) and realizes the infimum.
\end{proof}

\begin{proof}[Proof of Theorem~\ref{thm:examples}]
For the simple roots and fundamental weights we have
\[
\begin{aligned}
 \alpha_i(t\princ)&=t, &
 \alpha_i\circ\op&=\alpha_{n-i},\\
 \omega_i(t\princ)&=\tfrac12 i(n-i)t, &
 \omega_i\circ\op&=\omega_{n-i}.
\end{aligned}
\]
The second identity for the weights uses \(\sum_j x_j=0\).
The simple roots are a basis, and evaluation on \(r_j\) gives
\(\omega_i(r_j)=1\) for \(i=j\) and zero otherwise. Thus the
forms in each family are distinct, so only the middle index in
even dimension is fixed. The spectral radius is \(e^{\omega_1}\), so its fibers are
those of \(\omega_1\), also by Corollary~\ref{cor:transform}.
Both \(x_1-x_n\) and \(\norm{x}_2\) are invariant under opposition
and positively homogeneous of degree one. Lemma~\ref{lem:metric}
identifies the latter with translation length.

For the absolute trace let \(F(x)=\sum_j e^{x_j}\).
It is unbounded on the principal ray. Take
\[
 v=(n-1,-1,\ldots,-1)+\epsilon\princ,\qquad \epsilon>0 .
\]
Then \(v\in\Cplus\), \(v_1+v_n=n-2>0\), and as \(t\to+\infty\)
\[
 \begin{aligned}
 e^{-tv_1}F(tv)&=1+\sum_{j>1}e^{-t(v_1-v_j)}\longrightarrow1,\\
 e^{-tv_1}F(\op(tv))&=\sum_j e^{-t(v_1+v_j)}
                      \le n e^{-t(n-2)}\longrightarrow0.
 \end{aligned}
\]

This excludes opposition invariance of \(F\). All these functions
are definable and analytic on the open chamber. Applying
Theorem~\ref{thm:main} to the whole list proves both assertions.
\end{proof}

\begin{proposition}
For every \(n\ge3\) there are two-element fibers in
Theorem~\ref{thm:examples}\textup{(ii)}.
\end{proposition}
\begin{proof}
Start at a principal character and deform \(B\) to
\(B_t=B\Diag(e^{tv_1},\ldots,e^{tv_n})\) in the eigenbasis of \(A\),
where \(v=(n-1,-1,\ldots,-1)+\epsilon\princ\), \(\epsilon>0\).
Section~\ref{sec:twists} gives a path of Hitchin characters. Since
\(v_1>v_j\) for \(j>1\), \(v_1+v_n>0\) and \(B_{11}\ne0\) by
Lemma~\ref{lem:minors}, we obtain
\[
 \begin{aligned}
 e^{-tv_1}\tr B_t&=\sum_j B_{jj}e^{-t(v_1-v_j)}
                     \longrightarrow B_{11}\ne0,\\
 e^{-tv_1}\tr(B_t^{-1})&=\sum_j(B^{-1})_{jj}e^{-t(v_1+v_j)}
                     \longrightarrow0.
 \end{aligned}
\]
Thus for large \(t\) the character and its dual have different
positive traces on \(b\). They give the same opposition-invariant
data by \eqref{eq:op}.
\end{proof}

\subsection{Coordinates, differences and norms}
\begin{corollary}
For a prescribed \(c\) and any finite set of positive integer
exponents \(p\), there is one segment as in Theorem~\ref{thm:main}
on which the following fiber descriptions hold simultaneously.
All coordinate indices range from \(1\) to \(n\), and in the last
row \(p\) ranges over the chosen finite set.
\begin{center}
\begin{tabular}{@{}lll@{}}
\toprule
Function & Condition & Fiber\\
\midrule
\(x_j\) or \(e^{x_j}\) & \(2j\ne n+1\) & \(\{X\}\)\\
\(x_i-x_j\), \(i<j\) & \(i+j\ne n+1\) & \(\{X\}\)\\
\(x_i-x_j\), \(i<j\) & \(i+j=n+1\) & \(\dual{X}\)\\
\(\alpha_i+\alpha_{n-i}\), \(\omega_i+\omega_{n-i}\)
   & \(1\le i<n\) & \(\dual{X}\)\\
\((\sum_j x_j^{2p})^{1/(2p)}\) & \(p\in\Z_{\ge1}\) & \(\dual{X}\)\\
\bottomrule
\end{tabular}
\end{center}
\end{corollary}
\begin{proof}
We have \(x_j(t\princ)=(n+1-2j)t/2\) and \(x_j\circ\op=-x_{n+1-j}\).
Equality of the two forms on \(\fa\) would make
\(e_j+e_{n+1-j}\) a multiple of the all-ones vector, impossible
for \(n\ge3\). Exponentiation preserves equality. For a root
difference, use \(x_i-x_j=\sum_{h=i}^{j-1}\alpha_h\) in
\eqref{eq:linear}. The remaining functions are opposition-invariant
and positively homogeneous of degree one, with positive values on the ray.
The even power sum is strictly positive on the chamber, so its
positive root is analytic there and definable by a polynomial
equation and a sign condition. Theorem~\ref{thm:main} gives the
simultaneous assertion.
\end{proof}

For the missing middle index in odd dimension, the logarithmic
coordinate is zero on the principal ray and the eigenvalue modulus
is one. Ratios \(\alpha_i/\alpha_j\) are likewise constant on the
ray, since every simple root takes the value \(t\) there.
Neither type of data can distinguish principal characters.

\subsection{Vector data and orientation}
\begin{corollary}
Theorem~\ref{thm:main} holds for definable real analytic maps
\(F:\Cplus\to\R^s\), with the same criterion for opposition.
\end{corollary}

\begin{proof}
The constant case follows from \eqref{eq:principal}. Otherwise,
choose two points of the principal ray where \(F\) differs. A linear
functional on \(\R^s\) can be chosen nonzero on their difference of
values and, if \(F\circ\op\not\equiv F\), also on some
\(F(x)-F(\op x)\ne0\). These conditions exclude at most two proper hyperplanes. Their
complements are open dense, so the complements intersect.
For a finite family, make this choice separately for each map and
apply Theorem~\ref{thm:main} to the resulting list of scalar functions.
Equality of vector data implies equality of the chosen scalar
data, and \eqref{eq:op} gives the reverse fiber inclusion in
the invariant case.
\end{proof}

In particular, the oriented logarithmic spectrum and the characteristic
polynomial of the positive lift each determine the character, as both
recover the spectral radius. Exponentiating \(\omega_i\) gives the
spectral radius of the \(i\)-th exterior power. Indeed wedges
of \(i\) distinct eigenvectors form an eigenbasis with eigenvalues
the corresponding products, and the largest product uses the
first \(i\) entries. This gives the same fibers as \(\omega_i\).

\begin{corollary}
Let \(F:\Cplus\to\R\) be definable and real analytic, with
\(t\mapsto F(t\princ)\) nonconstant on \((0,\infty)\). For every essential simple closed curve \(c\), one can choose
\(\delta\) as in Theorem~\ref{thm:main} so that, even if
the orientation of each testing curve is chosen independently and
then forgotten, any consistent list of \(k\) values determines exactly
one duality class. More precisely, the sets
\[
 \prod_{j=0}^{k-1}
 \big\{F(x_{T_c^j\delta}(X)),F(\op x_{T_c^j\delta}(X))\big\}
\]
for \(X,Y\) intersect if and only if \(Y\in\dual{X}\).
The order of the \(k\) indices is retained.
\end{corollary}

\begin{proof}
For fixed \(X,Y\) in different duality classes, each choice of
orientations for the two lists gives the bound of Lemma~\ref{lem:edges}.
For each of the \(2^{2k}\) choices take the incidence set over
\(\{(X,Y):Y\notin\dual{X}\}\). Its parameter projection has
dimension at most \(P-1\) by the same fiber estimate as in
Theorem~\ref{thm:main}. Adjoin all these projections to the
exceptional set in that proof before choosing the integer point.
For the resulting \(\delta\), no two
distinct duality classes can give the same list. Conversely, reversing
all chosen orientations makes \(\tau X\) give precisely the list
produced by \(X\).
\end{proof}

If the unordered pair \(\{F(x),F(\op x)\}\) is recorded at each
curve, its average is invariant under opposition and agrees with
\(F\) on the principal ray. For the unoriented full spectrum
\(\{x,\op x\}\) one may simply read off \(x_1-x_n\). Both kinds of
data therefore have exactly the same duality ambiguity.

\begin{corollary}
One may prescribe the oriented starting curve and the topological type
of \(c\) in Theorem~\ref{thm:main}. For a nonempty family of
measurements satisfying the theorem, every successful pair
\(c,\delta\) fills \(S\), in the sense that no essential simple
curve has geometric intersection number zero with both.
\end{corollary}
\begin{proof}
Choose \(c\) of the desired type. By transitivity, take \(f\in\Mod(S)\)
sending the resulting \(\delta\) to the prescribed curve. Then
\[
 T_{fc}^j(f\delta)=fT_c^j\delta,\qquad
 \Phi_{F,fc,f\delta}(X)=\Phi_{F,c,\delta}(f^{-1}X).
\]
This preserves the fiber statement by \eqref{eq:action}. If an essential
simple curve \(\eta\) has \(i(\eta,c)=i(\eta,\delta)=0\), commutation of twists about disjoint or equal curves gives
\[
 T_\eta T_c^j\delta=T_c^jT_\eta\delta=T_c^j\delta
 \quad\Longrightarrow\quad
 \Phi_{F,c,\delta}(T_\eta X)=\Phi_{F,c,\delta}(X).
\]
This contradicts Lemma~\ref{lem:free} since \(T_\eta X\notin\dual{X}\).
\end{proof}

\section*{Use of generative AI tools}
The author used AI for research discussions
and typesetting this manuscript in \LaTeX. The author takes full
responsibility for the accuracy, integrity and scientific
contributions of this work.

\end{document}